\documentclass[oneside,american]{amsart}
\usepackage[T1]{fontenc}
\usepackage[latin9]{inputenc}
\usepackage{amstext}
\usepackage{amsthm}
\usepackage{amssymb}

\makeatletter
\numberwithin{equation}{section}
\numberwithin{figure}{section}
\theoremstyle{plain}
\newtheorem{thm}{\protect\theoremname}[section]
\theoremstyle{plain}
\newtheorem{lem}[thm]{\protect\lemmaname}
\theoremstyle{definition}
\newtheorem{defn}[thm]{\protect\definitionname}
\theoremstyle{remark}
\newtheorem*{rem*}{\protect\remarkname}
\theoremstyle{plain}
\newtheorem{prop}[thm]{\protect\propositionname}
\theoremstyle{remark}
\newtheorem{rem}[thm]{\protect\remarkname}
\theoremstyle{plain}
\newtheorem*{thm*}{\protect\theoremname}

\usepackage[pdftex,pdfpagelabels,bookmarks,hyperindex,hyperfigures]{hyperref}

\usepackage{thmtools}

\makeatother

\usepackage{babel}
\providecommand{\definitionname}{Definition}
\providecommand{\lemmaname}{Lemma}
\providecommand{\propositionname}{Proposition}
\providecommand{\remarkname}{Remark}
\providecommand{\theoremname}{Theorem}

\begin{document}
\title{The exact overlaps conjecture for diagonal self-affine sets}
\author{\noindent Ariel Rapaport}
\thanks{Funded by the European Union (ERC, DIM-FRACTAL, 101217774). Views
and opinions expressed are however those of the authors only and do
not necessarily reflect those of the European Union or the European
Research Council Executive Agency. Neither the European Union nor
the granting authority can be held responsible for them. This research
was also supported by the Israel Science Foundation (grant No. 619/22).}
\begin{abstract}
We establish an analogue of the exact overlaps conjecture for diagonal
self-affine sets, obtaining the expected dimension formula under essentially
necessary assumptions. We deduce this result by establishing the corresponding
dimension formula for homogeneous diagonal self-affine measures. Our
proof extends the recent argument of OpenAI for the one-dimensional
exact overlaps conjecture, combining it with ideas and methods from
previous works in the diagonal self-affine setting.
\end{abstract}

\maketitle

\section{Introduction}

\subsection{Setup and the main result}

Fix a finite nonempty index set $\Lambda$ and an integer $d\ge1$.
For each $i\in\Lambda$ and $1\le j\le d$, let $0\ne\lambda_{i,j}\in(-1,1)$
and $\tau_{i,j}\in\mathbb{R}$, and define $\varphi_{i,j}:\mathbb{R}\to\mathbb{R}$
by $\varphi_{i,j}(t)=\lambda_{i,j}t+\tau_{i,j}$ for $t\in\mathbb{R}$.
For each $i\in\Lambda$, define $\varphi_{i}:\mathbb{R}^{d}\to\mathbb{R}^{d}$
by
\[
\varphi_{i}(x)=\left(\varphi_{i,1}(x_{1}),...,\varphi_{i,d}(x_{d})\right)\text{ for }\left(x_{1},...,x_{d}\right)=x\in\mathbb{R}^{d}.
\]
Setting $\Phi:=\left\{ \varphi_{i}\right\} _{i\in\Lambda}$, the collection
$\Phi$ is called an affine diagonal iterated function system (IFS)
on $\mathbb{R}^{d}$.

It is well known (see \cite{Hut}) that there exists a unique nonempty
compact $K_{\Phi}\subset\mathbb{R}^{d}$ with $K_{\Phi}=\cup_{i\in\Lambda}\varphi_{i}(K_{\Phi})$.
It is called the attractor or self-affine set corresponding to $\Phi$.
The purpose of this paper is to compute the dimension of $K_{\Phi}$
under mild assumptions. In fact, we shall show that the dimension
of $K_{\Phi}$ attains its maximal possible value under virtually
necessary assumptions. In what follows, we denote the Hausdorff dimension
of $K_{\Phi}$ by $\dim_{H}K_{\Phi}$.

In the 1980s, Falconer \cite{falconer1988hausdorff} introduced a
natural upper bound for $\dim_{H}K_{\Phi}$, called the affinity dimension.\footnote{Falconer's original definition applies to general affine IFSs. In
the diagonal setting considered here, it is equivalent to the simpler
definition given below; see \cite[Theorem 2.1]{MR3336332}.} Denote by $S_{d}$ the symmetric group on $\left\{ 1,...,d\right\} $,
and for $\sigma\in\mathrm{S}_{d}$ and $s\ge0$, let $\phi_{\sigma}^{s}:\Lambda\rightarrow\mathbb{R}_{>0}$
be defined by
\[
\phi_{\sigma}^{s}(i):=\begin{cases}
\left|\lambda_{i,\sigma(1)}\right|\cdot...\cdot\left|\lambda_{i,\sigma(m)}\right|\cdot\left|\lambda_{i,\sigma(m+1)}\right|^{s-m} & \text{ if }s<d\\
\left|\lambda_{i,1}\cdot...\cdot\lambda_{i,d}\right|^{s/d} & \text{ if }s\ge d
\end{cases}\text{ for }i\in\Lambda,
\]
where $m:=\left\lfloor s\right\rfloor $. The affinity dimension of
$\Phi$, denoted by $\dim_{A}\Phi$, is defined to be the unique $s\ge0$
such that
\[
\max_{\sigma\in\mathrm{S}_{d}}\sum_{i\in\Lambda}\phi_{\sigma}^{s}(i)=1.
\]

Falconer \cite{falconer1988hausdorff} showed that $\dim_{A}\Phi$
is always an upper bound for $\dim_{H}K_{\Phi}$. Moreover, he showed
that when $\left|\lambda_{i,j}\right|<1/3$ for all $i\in\Lambda$
and $1\le j\le d$, the equality
\begin{equation}
\dim_{H}K_{\Phi}=\min\left\{ d,\dim_{A}\Phi\right\} \label{eq:dim K =00003D dim_A}
\end{equation}
holds for Lebesgue-almost every choice of the translations. It was
subsequently shown by Solomyak \cite{So} that the bound $1/3$ can
be replaced by $1/2$.

In view of these results, it is a natural and interesting problem
to find mild and explicit conditions under which (\ref{eq:dim K =00003D dim_A})
holds. There are, however, two obstructions that generally need to
be ruled out.

The first obstruction comes from exact overlaps. For each $1\le j\le d$,
set $\Phi_{j}:=\left\{ \varphi_{i,j}\right\} _{i\in\Lambda}$, which
is an affine IFS on $\mathbb{R}$. Denote by $\Lambda^{*}$ the set
of finite words over $\Lambda$, and for $i_{1}...i_{n}=u\in\Lambda^{n}$,
write $\varphi_{u,j}:=\varphi_{i_{1},j}\circ...\circ\varphi_{i_{n},j}$.
We say that $\Phi_{j}$ has no exact overlaps if $\varphi_{u,j}\ne\varphi_{v,j}$
for all distinct $u,v\in\Lambda^{*}$. As demonstrated by various
carpet-like examples (see, e.g., \cite{MR2298824,Bed,MR2947936,MR1183358,Mcm}),
it is generally necessary to assume that the systems $\Phi_{j}$ have
no exact overlaps.

The second obstruction arises when two distinct coordinates have identical
contraction ratios. Indeed, a modification of \cite[Example 1.2]{Ho}
gives a planar homothetic IFS whose coordinate IFSs have no exact
overlaps, but for which the dimension formula (\ref{eq:dim K =00003D dim_A})
fails. Thus, it is generally necessary to assume that for each $1\le j_{1}<j_{2}\le d$,
there exists $i\in\Lambda$ such that $\left|\lambda_{i,j_{1}}\right|\ne\left|\lambda_{i,j_{2}}\right|$.

The following theorem is our main result. It shows that ruling out
the two obstructions described above is sufficient for the dimension
formula to hold.
\begin{thm}
\label{thm:main result for sets}Suppose that
\begin{enumerate}
\item \label{enu:no EO for 1-dim sys in main for sets}$\Phi_{j}$ has no
exact overlaps for each $1\le j\le d$;
\item for each $1\le j_{1}<j_{2}\le d$ there exists $i\in\Lambda$ so that
$\left|\lambda_{i,j_{1}}\right|\ne\left|\lambda_{i,j_{2}}\right|$.
\end{enumerate}
Then $\dim_{H}K_{\Phi}=\min\left\{ d,\dim_{A}\Phi\right\} $.
\end{thm}

\subsection{Background and previous results}

We first discuss the case $d=1$, which has attracted considerable
attention over the years. In fact, one of the central conjectures
in fractal geometry, posed by Simon \cite{simon_EO_conjecture} and
known as the exact overlaps conjecture, asserts that (\ref{eq:dim K =00003D dim_A})
holds whenever $d=1$ and $\Phi$ has no exact overlaps. This conjecture
was resolved only recently, as discussed below. Our main result, Theorem
$\ref{thm:main result for sets}$, may be viewed as a higher-dimensional
non-conformal analogue of the exact overlaps conjecture.

It is a classical result, going back to Moran \cite{Mor-self-similar},
that (\ref{eq:dim K =00003D dim_A}) holds whenever $d=1$ and $\Phi$
satisfies the so-called open set condition. Roughly speaking, this
condition is a relaxation of the requirement that the sets $\left\{ \varphi_{i}\left(K_{\Phi}\right)\right\} _{i\in\Lambda}$
be pairwise disjoint.

When these sets overlap substantially, determining the dimension becomes
considerably more difficult. A major breakthrough in the overlapping
case was achieved by Hochman \cite{Ho1}, who showed that (\ref{eq:dim K =00003D dim_A})
holds whenever $d=1$ and $\Phi$ is exponentially separated. Exponential
separation is a stronger, quantitative version of the absence of exact
overlaps.

Further progress on the conjecture was obtained in \cite{MR4929167,Rap-EO,rapaport20203maps,Var-Bernoulli}.
Particularly relevant is the work of Varjú \cite{Var-Bernoulli},
who established a version of the conjecture for Bernoulli convolutions.
These are self-similar measures on the line associated with homogeneous
IFSs consisting of two maps. Recall that $\Phi$ is said to be homogeneous
if all its maps have the same linear part.

Very recently, the exact overlaps conjecture was resolved independently
by OpenAI \cite{OpenAI-EO} and by Kittle and Kogler \cite{KittleKogler-EO},
who also relied on AI but employed somewhat different techniques.
Our proof of Theorem $\ref{thm:main result for sets}$ extends the
argument developed by OpenAI.

We now turn to the case $d>1$. Bárány, Rams, and Simon \cite{BaRaSi}
applied Hochman's work \cite{Ho1} to establish (\ref{eq:dim K =00003D dim_A})
when $d=2$, the coordinate IFSs $\Phi_{1}$ and $\Phi_{2}$ are exponentially
separated, and the similarity dimension of either $\Phi_{1}$ or $\Phi_{2}$
is at most $1$. In \cite{Rap_SA_diag}, the author extended \cite{Ho1}
and established Theorem $\ref{thm:main result for sets}$ with condition
(\ref{enu:no EO for 1-dim sys in main for sets}) replaced by the
stronger assumption that each $\Phi_{j}$ is exponentially separated.
In \cite{RapRenBerRd}, Ren and the author extended the works of Breuillard
and Varjú \cite{BV-transcendent} and Varjú \cite{Var-Bernoulli},
establishing Theorem $\ref{thm:main result for sets}$ with the additional
restrictions that $\Phi$ is homogeneous and its translations are
rational. Thus, Theorem $\ref{thm:main result for sets}$ extends
both results, replacing the exponential separation assumption in \cite{Rap_SA_diag}
with the absence of exact overlaps and removing the homogeneity and
rationality restrictions from \cite{RapRenBerRd}.

\subsection{Main result for measures}

Theorem $\ref{thm:main result for sets}$ will be deduced from a result
concerning the dimension of self-affine measures. Let $p=(p_{i})_{i\in\Lambda}$
be a probability vector. It is well known (see \cite{Hut}) that there
exists a unique Borel probability measure $\mu$ on $\mathbb{R}^{d}$
satisfying $\mu=\sum_{i\in\Lambda}p_{i}\cdot\varphi_{i}\mu$, where
$\varphi_{i}\mu:=\mu\circ\varphi_{i}^{-1}$ denotes the push-forward
of $\mu$ via $\varphi_{i}$. This measure is supported on $K_{\Phi}$
and is called the self-affine measure corresponding to $\Phi$ and
$p$.

By a result of Feng and Hu \cite[Theorem 2.11]{FH-dimension}, $\mu$
is exact dimensional. That is, there exists a number $\dim\mu$, called
the dimension of $\mu$, such that
\[
\lim_{\delta\downarrow0}\frac{\log\mu(B(x,\delta))}{\log\delta}=\dim\mu\quad\text{for }\mu\text{-a.e. }x,
\]
where $B(x,\delta)$ denotes the closed ball with centre $x$ and
radius $\delta$. Since $\mu$ is supported on $K_{\Phi}$, we have
$\dim_{H}K_{\Phi}\ge\dim\mu$.

As in the case of self-affine sets, the dimension of $\mu$ has a
natural upper bound, called the Lyapunov dimension. Throughout the
paper, the base of the logarithm is always $2$. For each $1\le j\le d$,
set
\[
\chi_{j}:=-\sum_{i\in\Lambda}p_{i}\log|\lambda_{i,j}|,
\]
and let $\sigma\in S_{d}$ be such that $\chi_{\sigma(j)}\le\chi_{\sigma(j+1)}$
for each $1\le j<d$. Let
\[
H(p):=-\sum_{i\in\Lambda}p_{i}\log p_{i}
\]
denote the entropy of $p$, and set 
\[
m(\Phi,p):=\max\left\{ 0\le j\le d:\chi_{\sigma(1)}+\cdots+\chi_{\sigma(j)}\le H(p)\right\} .
\]
With $m=m(\Phi,p)$, the Lyapunov dimension corresponding to $\Phi$
and $p$, denoted by $\dim_{L}(\Phi,p)$, is defined by
\[
\dim_{L}(\Phi,p):=\begin{cases}
m+\frac{H(p)-\chi_{\sigma(1)}-...-\chi_{\sigma(m)}}{\chi_{\sigma(m+1)}} & ,\text{ if }m<d\\
d\frac{H(p)}{\chi_{1}+...+\chi_{d}} & ,\text{ if }m=d
\end{cases}.
\]

Jordan, Pollicott, and Simon \cite{JPS} showed that $\dim_{L}(\Phi,p)$
is always an upper bound for $\dim\mu$. Moreover, they showed that
when $|\lambda_{i,j}|<1/2$ for all $i\in\Lambda$ and $1\le j\le d$,
the equality
\[
\dim\mu=\min\{d,\dim_{L}(\Phi,p)\}
\]
holds for Lebesgue-almost every choice of the translations.

The following theorem is our main result concerning the dimension
of self-affine measures.
\begin{thm}
\label{thm:main thm for measures}Suppose that
\begin{enumerate}
\item $\Phi$ is homogeneous (i.e., all its maps have the same linear part);
\item $\Phi_{j}$ has no exact overlaps for each $1\le j\le d$;
\item the numbers $\chi_{1},...,\chi_{d}$ are all distinct.
\end{enumerate}
Then $\dim\mu=\min\left\{ d,\dim_{L}(\Phi,p)\right\} $.
\end{thm}

When $d=1$, Theorem \ref{thm:main thm for measures} follows from
the recent works of OpenAI \cite{OpenAI-EO} and Kittle and Kogler
\cite{KittleKogler-EO}, which do not require homogeneity. In \cite[Theorem 1.7]{Rap_SA_diag},
the conclusion of Theorem \ref{thm:main thm for measures} was established
under the stronger assumption that each $\Phi_{j}$ is exponentially
separated. In \cite[Theorem 1.4]{RapRenBerRd}, the same conclusion
was obtained under the assumptions of Theorem \ref{thm:main thm for measures},
with the additional restriction that the translations are rational.

In \cite{MR4955493}, Feng extended \cite[Theorem 1.7]{Rap_SA_diag}
to the nonhomogeneous setting, building on ideas from \cite{MR3836658}.
We expect that a similar approach could be adapted to remove the homogeneity
assumption from Theorem \ref{thm:main thm for measures}. We leave
this question open for future investigation.

Our main result for self-affine sets follows directly from Theorem
\ref{thm:main thm for measures}.
\begin{proof}[Proof of Theorem $\ref{thm:main result for sets}$]
The argument in \cite[Section 7]{Rap_SA_diag} can be used to deduce
Theorem $\ref{thm:main result for sets}$ from Theorem \ref{thm:main thm for measures}.
The deduction proceeds by passing to homogeneous subsystems of iterates
of $\Phi$ and using the inequality $\dim_{H}K_{\Phi}\ge\dim\nu$,
where $\nu$ is a self-affine measure associated with such a subsystem.
Since the absence of exact overlaps in each coordinate is preserved
when passing to subsystems of iterates, the argument applies almost
verbatim in the present setting, and we therefore omit the details.
\end{proof}
The remainder of the paper is devoted to the proof of Theorem \ref{thm:main thm for measures}.

\subsection{About the proof}

The proof of Theorem \ref{thm:main thm for measures} extends the
argument of \cite{OpenAI-EO} to the higher-dimensional non-conformal
setting considered here. Our proof also relies on ideas and tools
developed in the author's earlier work \cite{Rap_SA_diag} and in
the joint work with Ren \cite{RapRenBerRd}.

Extending the argument of \cite{OpenAI-EO} to our setting requires
several new ideas. Among these is the development of an analogue of
\cite[Lemma 3.2]{OpenAI-EO}, formulated here as Theorem \ref{thm:lb on ber cont}.
Its proof is perhaps the main technical contribution of the paper.
An important feature of this proof is the replacement of the random
partitions employed in \cite{OpenAI-EO} with deterministic adapted
partitions. We believe that this change considerably simplifies the
argument. For clarity of exposition, we establish our main result
for self-affine measures assuming Theorem \ref{thm:lb on ber cont},
deferring the proof of this technical result until afterwards.

Another simplification comes from proving the main result for measures
only in the homogeneous case. This restriction makes the argument
much easier to follow, while still being sufficient for proving our
main result for self-affine sets. Beyond these choices, we have made
an effort to present the entire argument in a clear and systematic
manner. We find the argument in \cite{OpenAI-EO} somewhat difficult
to follow in its original presentation, and hope that our exposition
makes the underlying ideas and the structure of the proof more transparent.

\medskip{}

\noindent \textbf{Organization of the paper.} In Section \ref{sec:Preliminaries},
we introduce the necessary notation, describe our setup, and recall
some results from earlier work. In Section \ref{sec:Proof-of-main result for measures},
we establish Theorem \ref{thm:main thm for measures}, our main result
for self-affine measures, relying on Theorem \ref{thm:lb on ber cont}.
Finally, in Section \ref{sec:Proof-of-Theorem lb on ber cont}, we
prove Theorem \ref{thm:lb on ber cont}.

\medskip{}

\noindent \textbf{AI Declaration.} The author used OpenAI's ChatGPT
(GPT-6) for language assistance, improving the writing of the manuscript,
and reviewing mathematical proofs. All mathematical results and arguments
were developed by the author, who takes full responsibility for the
content of the paper.

\section{\label{sec:Preliminaries}Preliminaries}

\subsection{Basic notation}

For a metric space $X$, denote by $\mathcal{M}(X)$ the collection
of all compactly supported Borel probability measures on $X$. Given
another metric space $Y$, a Borel map $f:X\rightarrow Y$, and a
measure $\nu\in\mathcal{M}(X)$, we write $f\nu:=\nu\circ f^{-1}$
for the pushforward of $\nu$ via $f$. For a Borel set $E\subset X$
with $\nu(E)>0$, we denote by $\nu_{E}$ the conditioning of $\nu$
on $E$. That is, $\nu_{E}:=\frac{1}{\nu(E)}\nu|_{E}$, where $\nu|_{E}$
is the restriction of $\nu$ to $E$.

Given a partition $\mathcal{Q}$ of a set $X$ and $x\in X$, write
$\mathcal{Q}(x)$ for the atom of $\mathcal{Q}$ containing $x$.
Given another partition $\mathcal{Q}'$ of $X$, set
\[
\mathcal{Q}\vee\mathcal{Q}':=\left\{ Q\cap Q'\::\:Q\in\mathcal{Q}\text{ and }Q'\in\mathcal{Q}'\right\} .
\]

For an integer $k\ge0$, we write $[k]$ to represent the set $\{1,...,k\}$,
with the convention that $[0]=\emptyset$.

\subsubsection*{Relations between parameters}

Given $R_{1},R_{2}\in\mathbb{R}$ with $R_{1},R_{2}\ge1$, we write
$R_{1}\ll R_{2}$ in order to indicate that $R_{2}$ is large with
respect to $R_{1}$. Formally, this means that $R_{2}\ge f(R_{1})$,
where $f$ is an unspecified function from $[1,\infty)$ into itself.
The values attained by $f$ are assumed to be sufficiently large in
a manner depending on the specific context.

Similarly, given $0<\epsilon_{1},\epsilon_{2}<1$ we write $R_{1}\ll\epsilon_{1}^{-1}$,
$\epsilon_{2}^{-1}\ll R_{2}$ and $\epsilon_{1}^{-1}\ll\epsilon_{2}^{-1}$
in order to respectively indicate that $\epsilon_{1}$ is small with
respect to $R_{1}$, $R_{2}$ is large with respect to $\epsilon_{2}$,
and $\epsilon_{2}$ is small with respect to $\epsilon_{1}$.

The relation $\ll$ is clearly transitive. That is, if $R_{1}\ll R_{2}$
and for $R_{3}\ge1$ we have $R_{2}\ll R_{3}$, then also $R_{1}\ll R_{3}$.
For instance, the sentence `Let $m\ge1$, $k\ge K(m)\ge1$ and $n\ge N(m,k)\ge1$
be given' is equivalent to `Let $m,k,n\ge1$ be with $m\ll k\ll n$'.

\subsection{The setup}

Let $\Lambda$ be a finite nonempty index set, and let $d\ge1$ be
an integer.

For each $1\le j\le d$, let $0\ne\lambda_{j}\in(-1,1)$, and suppose
that $\left|\lambda_{1}\right|,...,\left|\lambda_{d}\right|$ are
all distinct. For $i\in\Lambda$ and $1\le j\le d$, let $\tau_{i,j}\in\mathbb{R}$
and define $\varphi_{i,j}:\mathbb{R}\to\mathbb{R}$ by
\[
\varphi_{i,j}(t)=\lambda_{j}t+\tau_{i,j}\quad\text{for }t\in\mathbb{R}.
\]
Set $\Phi_{j}:=\left\{ \varphi_{i,j}\right\} _{i\in\Lambda}$.

For $i\in\Lambda$, let $\varphi_{i}:\mathbb{R}^{d}\to\mathbb{R}^{d}$
be defined by
\[
\varphi_{i}(x)=\left(\varphi_{i,1}(x_{1}),\ldots,\varphi_{i,d}(x_{d})\right)\quad\text{for }(x_{1},\ldots,x_{d})=x\in\mathbb{R}^{d},
\]
 and set $\Phi:=\left\{ \varphi_{i}\right\} _{i\in\Lambda}$.

Let $p=(p_{i})_{i\in\Lambda}$ be a probability vector. By discarding
indices $i\in\Lambda$ with $p_{i}=0$, we may assume that $p_{i}>0$
for every $i\in\Lambda$. Since the conclusion of Theorem \ref{thm:main thm for measures}
is trivial when $\Lambda$ is a singleton, we may also assume that
$|\Lambda|>1$.

Let $\mu$ denote the self-affine measure associated with $\Phi$
and $p$. That is, $\mu$ is the unique element of $\mathcal{M}\left(\mathbb{R}^{d}\right)$
satisfying
\begin{equation}
\mu=\sum_{i\in\Lambda}p_{i}\cdot\varphi_{i}\mu.\label{eq:def rel of mu}
\end{equation}

For $i_{1}...i_{n}=u\in\Lambda^{*}$, write $\varphi_{u}:=\varphi_{i_{1}}\circ...\circ\varphi_{i_{n}}$
and $p_{u}:=p_{i_{1}}...p_{i_{n}}$. By replacing $\left(\Phi,p\right)$
with $\left(\left\{ \varphi_{u}\right\} _{u\in\Lambda^{2}},\left(p_{u}\right)_{u\in\Lambda^{2}}\right)$
if necessary, and retaining the same notation, we may assume that
$\lambda_{j}>0$ for every $1\le j\le d$. This replacement does not
change $\mu$ or its Lyapunov dimension. Moreover, by permuting the
coordinates of $\mathbb{R}^{d}$ if necessary (again without changing
the notation), we may assume that $\lambda_{j}>\lambda_{j+1}$ for
each $1\le j<d$.

For $1\le j\le d$, set $\chi_{j}:=-\log\lambda_{j}$. For $i\in\Lambda$,
set $\tau_{i}=\left(\tau_{i,1},...,\tau_{i,d}\right)$, and write
$\lambda:=\left(\lambda_{1},...,\lambda_{d}\right)$.

For $n\in\mathbb{Z}_{>0}$, denote by $\theta_{n}$ the $n$-th discrete
approximation of $\mu$; that is,
\[
\theta_{n}:=\sum_{u\in\Lambda^{n}}p_{u}\delta_{\varphi_{u}(0)},
\]
where $\delta_{x}$ denotes the Dirac measure at $x\in\mathbb{R}^{d}$.

\subsection{Algebraic notations}

Let $\{e_{1},...,e_{d}\}$ be the standard basis of $\mathbb{R}^{d}$.
Given $J\subset[d]$, let $\pi_{J}:\mathbb{R}^{d}\rightarrow\mathbb{R}^{J}$
be defined by $\pi_{J}(x)=\left(\left\langle e_{j},x\right\rangle \right)_{j\in J}$
for $x\in\mathbb{R}^{d}$. We write $\pi_{j}$ in place of $\pi_{\{j\}}$
for $1\le j\le d$.

Let $\mathbb{R}_{>0}$ be the group of positive real numbers. For
$r=(r_{1},...,r_{d})$ and $r'=(r_{1}',...,r_{d}')$ in $\mathbb{R}_{>0}^{d}$,
set
\[
rr':=(r_{1}r_{1}',...,r_{d}r_{d}')\text{ and }r^{-1}:=(r_{1}^{-1},...,r_{d}^{-1}),
\]
which makes $\mathbb{R}_{>0}^{d}$ into a multiplicative group. We
write $r'\le r$ whenever $r'_{j}\le r_{j}$ for each $1\le j\le d$.

For $(x_{1},...,x_{d})=x\in\mathbb{R}^{d}$ set
\[
rx:=(r_{1}x_{1},...,r_{d}x_{d}),
\]
which defines an action of $\mathbb{R}_{>0}^{d}$ on $\mathbb{R}^{d}$.
Note that $\varphi_{i}(x)=\lambda x+\tau_{i}$ for each $i\in\Lambda$.
We often write $r'/r$ and $x/r$ in place of $r^{-1}r'$ and $r^{-1}x$.
For $c\in\mathbb{R}$, we retain the usual notation $cx=(cx_{1},\ldots,cx_{d})$
for scalar multiplication.

Let $S_{r}:\mathbb{R}^{d}\rightarrow\mathbb{R}^{d}$ be defined by
$S_{r}(x):=rx$. By iterating the relation (\ref{eq:def rel of mu}),
it is immediate that for each $n\ge0$ and $k>0$,
\begin{equation}
S_{\lambda^{n}}\mu=S_{\lambda^{n}}\theta_{k}*S_{\lambda^{n+k}}\mu,\label{eq:convolution identity}
\end{equation}
where the right hand side denotes the convolution of $S_{\lambda^{n}}\theta_{k}$
with $S_{\lambda^{n+k}}\mu$.

For $(x_{1},...,x_{d})=x\in\mathbb{R}^{d}$, set
\[
\left\lfloor x\right\rfloor :=\left(\left\lfloor x_{1}\right\rfloor ,...,\left\lfloor x_{d}\right\rfloor \right),
\]
where $\left\lfloor t\right\rfloor $ is the integral part of $t\in\mathbb{R}$.
We denote by $|x|_{\infty}$ the $\sup$ norm of $x$; that is, $|x|_{\infty}:=\max_{1\le j\le d}|x_{j}|$.

\subsection{\label{subsec:Notions-of-entropy}Notions of entropy}

\subsubsection*{Shannon entropy}

Let $X$ be a discrete random vector taking values in $\mathbb{R}^{m}$
for some $m\ge1$. Its Shannon entropy is defined by
\[
H(X):=-\sum_{x\in\mathbb{R}^{m}}\mathbb{P}(X=x)\log\mathbb{P}(X=x).
\]
If $\nu$ is the distribution of $X$, we write $H(\nu):=H(X)$.

\subsubsection*{Entropy of a partition}

Let $m\ge1$ be an integer, and let $\text{\ensuremath{\nu}}\in\mathcal{M}\left(\mathbb{R}^{m}\right)$.
Given a countable Borel partition $\mathcal{D}$ of $\mathbb{R}^{m}$,
the entropy of $\nu$ with respect to $\mathcal{D}$ is defined by
\[
H(\nu,\mathcal{D}):=-\sum_{D\in\mathcal{D}}\nu(D)\log\nu(D).
\]
If $\mathcal{E}$ is another countable Borel partition of $\mathbb{R}^{m}$,
the conditional entropy given $\mathcal{E}$ is defined as follows:
\[
H(\nu,\mathcal{D}\mid\mathcal{E}):=\sum_{E\in\mathcal{E}}\nu(E)\cdot H(\nu_{E},\mathcal{D}).
\]
When $\nu$ is finitely supported, the same definitions apply to arbitrary
partitions, not necessarily countable.

For basic properties of entropy and conditional entropy of a partition,
we refer the reader to \cite[Section 3.1]{Ho1}. These properties
will often be used without further reference.

\subsubsection*{Average entropy}

For a bounded random vector $X$ in $\mathbb{R}^{d}$ and $r\in\mathbb{R}_{>0}^{d}$
we set
\begin{equation}
H\left(X;r\right):=\int_{[0,1)^{d}}H\left(\left\lfloor X/r+x\right\rfloor \right)\:dx.\label{eq:def of avg ent}
\end{equation}
We call $H\left(X;r\right)$ the average entropy of $X$ at scale
$r$. Given $r'\in\mathbb{R}_{>0}^{d}$, we also set
\[
H\left(X;r\mid r'\right):=H\left(X;r\right)-H\left(X;r'\right).
\]
If $\nu$ is the distribution of $X$, we write $H\left(\nu;r\right)$
and $H\left(\nu;r\mid r'\right)$ in place of $H\left(X;r\right)$
and $H\left(X;r\mid r'\right)$.

An averaging procedure of this kind was used by Wang \cite{MR2824843}.
In the case $d=1$, average entropy plays an important role in the
papers \cite{BV-transcendent,varju2019absolute}. The non-conformal
formulation used here was employed by Ren and the author in \cite{RapRenBerRd}.
The main advantage of averaging is that it eliminates certain error
terms that would otherwise arise. Some basic properties of average
entropy are provided in Section \ref{subsec:Basic-properties-of avg ent}.

\subsection{\label{subsec:Sequences-with-integral ratios}Sequences with integral
ratios}

To avoid certain error terms that would be problematic in our arguments,
we shall often work with average conditional entropies of the form
$H\left(\nu;r\mid Nr\right)$, where $\nu\in\mathcal{M}\left(\mathbb{R}^{d}\right)$,
$r\in\mathbb{R}_{>0}^{d}$, and $N\in\mathbb{Z}_{>0}^{d}$. For this
reason, in this subsection we construct a sequence $\{s_{n}\}_{n\ge0}\subset\mathbb{R}_{>0}^{d}$
such that
\[
s_{n}/s_{n+1}\in\mathbb{Z}_{>0}^{d}\quad\text{and}\quad\left|s_{n}/\lambda^{n}\right|_{\infty},\left|\lambda^{n}/s_{n}\right|_{\infty}=O(1)\quad\text{for all }n\ge0.
\]

For each $1\le j\le d$, let us define by induction a sequence $\{s_{n,j}\}_{n\ge0}\subset(0,1]$
such that $s_{n,j}\ge\lambda_{j}^{n}$ for $n\ge0$. Let $1\le j\le d$
be given, and set $s_{0,j}:=1$. Let $n\ge0$ and suppose that $s_{n,j}$
has already been chosen. Let $b_{n+1,j}\in\mathbb{Z}_{>0}$ be the
unique power of $2$ such that 
\[
\frac{s_{n,j}}{b_{n+1,j}}\ge\lambda_{j}^{n+1}>\frac{s_{n,j}}{2b_{n+1,j}},
\]
and set $s_{n+1,j}=s_{n,j}/b_{n+1,j}$. This completes the inductive
construction of $\{s_{n,j}\}_{n\ge0}$.

For $n\ge0$, set
\[
s_{n}:=\left(s_{n,1},...,s_{n,d}\right).
\]
By construction, $s_{n}/s_{n'}\in\mathbb{Z}_{>0}^{d}$ for integers
$n'\ge n\ge0$. Moreover,
\begin{equation}
\lambda_{j}^{n}\le s_{n,j}<2\lambda_{j}^{n}\;\text{ for }1\le j\le d\text{ and }n\ge0.\label{eq:prop of sequences}
\end{equation}

\subsection{\label{subsec:Basic-properties-of avg ent}Basic properties of average
entropy}

We begin with the following translation invariance property, which
follows directly from the definition of average entropy.
\begin{lem}
\label{lem:trans inv of avg ent}Let $X$ be a bounded random vector
in $\mathbb{R}^{d}$, let $x\in\mathbb{R}^{d}$, and let $r\in\mathbb{R}_{>0}^{d}$.
Then $H\left(X+x;r\right)=H\left(X;r\right)$.
\end{lem}

The following lemma is established in \cite[Lemma 2.2]{RapRenBerRd}.
\begin{lem}
\label{lem:cond avg ent is pos =000026 ub}Let $X$ be a bounded random
vector in $\mathbb{R}^{d}$, and let $r=(r_{1},...,r_{d})$ and $r'=(r_{1}',...,r_{d}')$
be in $\mathbb{R}_{>0}^{d}$ with $r\le r'$. Then
\[
0\le H\left(X;r\mid r'\right)\le\sum_{j=1}^{d}\log\left\lceil r_{j}'/r_{j}\right\rceil ,
\]
where, for $t\in\mathbb{R}$, $\lceil t\rceil$ denotes the smallest
integer greater than or equal to $t$.
\end{lem}

We shall also need the following concavity property, which follows
directly from \cite[Lemma 2.4]{RapRenBerRd}; see also \cite[Lemma 10]{varju2019absolute}
for the one-dimensional case.
\begin{lem}
\label{lem:conc of cond ent across scales}Let $r,r'\in\mathbb{R}_{>0}^{d}$
be such that $r'/r\in\mathbb{Z}_{>0}^{d}$. Then $H\left(\nu;r\mid r'\right)$
is concave as a function of $\nu\in\mathcal{M}\left(\mathbb{R}^{d}\right)$.
\end{lem}

Combining Lemmas \ref{lem:trans inv of avg ent} and \ref{lem:conc of cond ent across scales},
we obtain the following convolution inequality.
\begin{lem}
\label{lem:conv don't dec}For $\xi,\nu\in\mathcal{M}(\mathbb{R}^{d})$
and $r,r'\in\mathbb{R}_{>0}^{d}$ with $r'/r\in\mathbb{Z}_{>0}^{d}$,
we have $H\left(\xi*\nu;r\mid r'\right)\ge H\left(\nu;r\mid r'\right)$.
\end{lem}

We finish this subsection by applying the preceding lemmas to the
following quantities, which will play a central role in the proof
of the main result. For $l,n\in\mathbb{Z}_{\ge0}$ and $m\in\mathbb{Z}_{>0}$,
set
\[
g_{l,m}(n):=H\left(S_{\lambda^{n}}\mu;s_{l+m}\mid s_{l}\right).
\]
By Lemma \ref{lem:cond avg ent is pos =000026 ub} and (\ref{eq:prop of sequences}),
\begin{equation}
0\le g_{l,m}(n)\le d\log\left\lceil 2\lambda_{d}^{-m}\right\rceil .\label{eq:lb and ub on g}
\end{equation}
Moreover, by (\ref{eq:convolution identity}) and Lemma \ref{lem:conv don't dec},
\begin{equation}
g_{l,m}(n)\ge g_{l,m}(n+k)\text{ for }k\in\mathbb{Z}_{>0}.\label{eq:monotonicity of g}
\end{equation}

\subsection{\label{subsec:Non-conformal-partitions}Non-conformal partitions}

For $n\in\mathbb{Z}_{\ge0}$, let $\mathcal{D}_{n}$ denote the level-$n$
dyadic partition of $\mathbb{R}$; that is,
\[
\mathcal{D}_{n}:=\left\{ \Bigl[\frac{k}{2^{n}},\frac{k+1}{2^{n}}\Bigr)\::\:k\in\mathbb{Z}\right\} .
\]
 Given $t\in\mathbb{R}_{\ge0}$, we write $\mathcal{D}_{t}$ in place
of $\mathcal{D}_{\lfloor t\rfloor}$.

For each $n\in\mathbb{Z}_{\ge0}$, define the following non-conformal
partition of $\mathbb{R}^{d}$:
\[
\mathcal{E}_{n}:=\left\{ D_{1}\times...\times D_{d}\::\:D_{j}\in\mathcal{D}_{\chi_{j}n}\text{ for }1\le j\le d\right\} .
\]
The cells of $\mathcal{E}_{n}$ have side lengths comparable to $\lambda_{j}^{n}$
in the $j$-th coordinate. The use of these partitions in the study
of the dimension of diagonal self-affine measures was initiated in
\cite{Rap_SA_diag}.

Given $C\ge1$, we say that two Borel partitions $\mathcal{D}$ and
$\mathcal{E}$ of $\mathbb{R}^{d}$ are $C$-commensurable if, for
each $D\in\mathcal{D}$ and $E\in\mathcal{E}$,
\[
\#\left\{ E'\in\mathcal{E}\::\:E'\cap D\ne\emptyset\right\} \le C\;\text{ and }\;\#\left\{ D'\in\mathcal{D}\::\:D'\cap E\ne\emptyset\right\} \le C.
\]
It is easy to verify that, for every $x\in\mathbb{R}^{d}$ and $n\ge0$,
\begin{equation}
T_{x}^{-1}\mathcal{E}_{n}\text{ and }\mathcal{E}_{n}\text{ are }O(1)\text{-commensurable},\label{eq:commens part by T_x}
\end{equation}
where $T_{x}(y):=x+y$ for $y\in\mathbb{R}^{d}$.

For later use, set
\[
\kappa:=\chi_{d}\dim\mu-\sum_{j=1}^{d-1}(\chi_{d}-\chi_{j}).
\]
We shall need the following lemma, established in \cite[Lemma 4.1]{Rap_SA_diag}.
\begin{lem}
\label{lem:entr-dimens}Suppose that $\dim\pi_{[d-1]}\mu=d-1$. Then,
\[
\lim_{n\to\infty}\frac{1}{n}H(\mu,\mathcal{E}_{n})=\kappa.
\]
\end{lem}

\section{\label{sec:Proof-of-main result for measures}Proof of the main result
for self-affine measures}

In this section, we prove Theorem \ref{thm:main thm for measures}.
The proof relies on Theorem \ref{thm:lb on ber cont}, which is stated
in Section \ref{subsec:Lower-bound-on ber cont}. For clarity of exposition,
we defer the proof of Theorem \ref{thm:lb on ber cont} to Section
\ref{sec:Proof-of-Theorem lb on ber cont}.

\subsection{Entropy increase}
\begin{defn}
\label{def:c_ell(nu)}Let $\nu\in\mathcal{M}\left(\mathbb{R}^{d}\right)$
be finitely supported, and set $F:=\mathrm{supp}(\nu)$. For $\ell\in\mathbb{Z}$,
denote by $\Theta_{\ell}(F)$ the set of unordered pairs $\{x,y\}\subset F$
satisfying
\[
\left|\lambda^{1-\ell}(x-y)\right|_{\infty}<1\le\left|\lambda^{-\ell}(x-y)\right|_{\infty},
\]
and write
\[
c_{\ell}(\nu):=\max\left\{ \sum_{e\in\Theta_{\ell}(F)}w_{e}\::\:\begin{array}{c}
(w_{e})_{e\in\Theta_{\ell}(F)}\subset\mathbb{R}_{\ge0}\text{ and }\\
\frac{1}{2}\sum_{e\in\Theta_{\ell}(F)}1_{\{x\in e\}}w_{e}\le\nu\{x\}\text{ for all }x\in F
\end{array}\right\} .
\]
Here and below, $1_{\{...\}}$ equals $1$ if the condition in braces
holds and $0$ otherwise. We call $c_{\ell}(\nu)$ the $\lambda$-Bernoulli
content of $\nu$ at scale $\ell$.
\end{defn}

We say that $\beta\in\mathcal{M}\left(\mathbb{R}^{d}\right)$ is a
Bernoulli measure if there exist distinct $x,y\in\mathbb{R}^{d}$
such that $\beta\{x\}=\beta\{y\}=1/2$.
\begin{rem*}
In the notation of Definition \ref{def:c_ell(nu)}, $c_{\ell}(\nu)$
is the largest total weight of Bernoulli measures supported on pairs
in $\Theta_{\ell}(F)$ that can occur in a convex decomposition of
$\nu$.
\end{rem*}
The purpose of this subsection is to establish the following proposition.
\begin{prop}
\label{prop:ent increase}Suppose that $\dim\mu<d$ and that $\dim\pi_{J}\mu=|J|$
for every proper subset $J$ of $[d]$. Then there exist $\delta>0$
and $M>1$ such that for all $m\in\mathbb{Z}_{\ge M}$, $l,n\in\mathbb{Z}_{\ge0}$,
and $k\in\mathbb{Z}_{>0}$,
\[
g_{l,m}(n)\ge g_{l,m}(n+k)+\delta c_{l+m-n}(\theta_{k}).
\]
\end{prop}

The proof of Proposition \ref{prop:ent increase} relies on the following
proposition, which follows directly from \cite[Propositions 3.5 and 4.2]{RapRenBerRd}.
Although Proposition 4.2 is stated for integer translations, its proof
applies without change to arbitrary real translations.
\begin{prop}
\label{prop:ent inc bernoulli}Suppose that $\dim\mu<d$ and that
$\dim\pi_{J}\mu=|J|$ for every proper subset $J$ of $[d]$. Then
for each $0<\epsilon<1$ there exist $\delta=\delta(\epsilon)>0$
and $M=M(\epsilon)>1$ such that the following holds. Let $m\in\mathbb{Z}_{\ge M}$,
$l,n\in\mathbb{Z}_{\ge0}$, and $\beta\in\mathcal{M}\left(\mathbb{R}^{d}\right)$
be a Bernoulli measure with
\[
\epsilon\le\mathrm{diam}\left(\mathrm{supp}\left(S_{s_{l+m}}^{-1}\beta\right)\right)\le\epsilon^{-1}.
\]
Then,
\[
H\left(\beta*S_{\lambda^{n}}\mu;s_{l+m}\mid s_{l}\right)\ge H\left(S_{\lambda^{n}}\mu;s_{l+m}\mid s_{l}\right)+\delta.
\]
\end{prop}

\begin{proof}[Proof of Proposition \ref{prop:ent increase}]
Let $C>1$ be a large global constant depending only on $d$ and
$\Phi$, and let $0<\delta<1$, $l,n\in\mathbb{Z}_{\ge0}$, and $k,m\in\mathbb{Z}_{>0}$
be with $1\ll C\ll\delta^{-1},m$. Setting $\ell:=l+m-n$, it follows
directly from the definition of $c_{\ell}(\theta_{k})$ that there
exist $N\in\mathbb{Z}_{\ge0}$, $\nu,\beta_{1},...,\beta_{N}\in\mathcal{M}\left(\mathbb{R}^{d}\right)$,
and a probability vector $(q_{i})_{i=0}^{N}$, such that $c_{\ell}(\theta_{k})=\sum_{i=1}^{N}q_{i}$,
$\theta_{k}=q_{0}\nu+\sum_{i=1}^{N}q_{i}\beta_{i}$, and for each
$1\le i\le N$ it holds that $\beta_{i}$ is a Bernoulli measure with
\begin{equation}
1\le\mathrm{diam}\left(\mathrm{supp}(S_{\lambda^{\ell}}^{-1}\beta_{i})\right)\le C.\label{eq:<=00003Ddiam(supp))<=00003DC}
\end{equation}

From (\ref{eq:convolution identity}) and by Lemmas \ref{lem:conc of cond ent across scales}
and \ref{lem:conv don't dec},
\begin{multline}
g_{l,m}(n)=H\left(\left(q_{0}S_{\lambda^{n}}\nu+\sum_{i=1}^{N}q_{i}S_{\lambda^{n}}\beta_{i}\right)*S_{\lambda^{n+k}}\mu;s_{l+m}\mid s_{l}\right)\\
\ge q_{0}g_{l,m}(n+k)+\sum_{i=1}^{N}q_{i}H\left(S_{\lambda^{n}}\beta_{i}*S_{\lambda^{n+k}}\mu;s_{l+m}\mid s_{l}\right).\label{eq:by conc in ent inc}
\end{multline}

Given $1\le i\le N$, it follows from (\ref{eq:prop of sequences})
and (\ref{eq:<=00003Ddiam(supp))<=00003DC}) that
\[
C^{-1}\le\mathrm{diam}\left(\mathrm{supp}\left(S_{s_{l+m}}^{-1}S_{\lambda^{n}}\beta_{i}\right)\right)\le C^{2}.
\]
Hence, by Proposition \ref{prop:ent inc bernoulli},
\[
H\left(S_{\lambda^{n}}\beta_{i}*S_{\lambda^{n+k}}\mu;s_{l+m}\mid s_{l}\right)\ge g_{l,m}(n+k)+\delta\text{ for }1\le i\le N.
\]
From this, by (\ref{eq:by conc in ent inc}), and since $c_{\ell}(\theta_{k})=\sum_{i=1}^{N}q_{i}$,
\[
g_{l,m}(n)\ge q_{0}g_{l,m}(n+k)+\sum_{i=1}^{N}q_{i}\left(g_{l,m}(n+k)+\delta\right)=g_{l,m}(n+k)+\delta c_{\ell}(\theta_{k}),
\]
which completes the proof of the proposition.
\end{proof}

\subsection{\label{subsec:Lower-bound-on ber cont}Lower bound on Bernoulli content
across scales}

In what follows, given $k\in\mathbb{Z}_{>0}$ and a finite nonempty
subset $F\subset\mathbb{R}^{d}$, write
\[
kF:=\left\{ x_{1}+...+x_{k}\::\:x_{1},...,x_{k}\in F\right\} .
\]

\begin{thm}
\label{thm:lb on ber cont}There exists an integer $M>1$, depending
only on $d$ and $\lambda$, such that for every $k,n\in\mathbb{Z}_{>0}$
and finitely supported $\nu\in\mathcal{M}\left(\mathbb{R}^{d}\right)$,
\[
k\left(H(\nu)-H\left(\nu,\mathcal{E}_{n}\right)\right)-\log\left|kF\right|\le Mk^{3}\sum_{\ell=n-M}^{\infty}c_{\ell}(\nu),
\]
where $F:=\mathrm{supp}(\nu)$.
\end{thm}

The proof of Theorem \ref{thm:lb on ber cont} is rather technical.
As noted above, we defer it to Section \ref{sec:Proof-of-Theorem lb on ber cont}
and first establish our main result assuming its validity.

\subsection{Bernoulli content of the discrete approximations}

Recall from Section \ref{subsec:Non-conformal-partitions} that
\[
\kappa:=\chi_{d}\dim\mu-\sum_{j=1}^{d-1}(\chi_{d}-\chi_{j}).
\]
Recall also that $\Phi$ has no exact overlaps if $\varphi_{u}\ne\varphi_{v}$
for all distinct $u,v\in\Lambda^{*}$. The purpose of this subsection
is to establish the following proposition.
\begin{prop}
\label{prop:pair mass in finite scale bands}Suppose that $\dim\mu<\min\left\{ \dim_{L}\left(\Phi,p\right),d\right\} $,
$\dim\pi_{[d-1]}\mu=d-1$, and $\Phi$ has no exact overlaps. Write
\[
\gamma:=\frac{1}{2}\left(1+\frac{H(p)}{\kappa}\right),
\]
and for each $n\in\mathbb{Z}_{>0}$, set $a_{n}:=\left\lceil \gamma n\right\rceil $.
Then there exist $\delta>0$ and $n_{0}\ge1$ such that, for every
$n\ge n_{0}$, there exists an integer $b_{n}\ge a_{n}$ for which
$\sum_{\ell=a_{n}}^{b_{n}}c_{\ell}\left(\theta_{n}\right)\ge\delta n$.
\end{prop}

\begin{rem*}
The number $\gamma$ is well defined, since the assumptions of the
proposition imply that $\kappa>0$. Indeed, when $d>1$, we have $\dim\mu\ge\dim\pi_{[d-1]}\mu=d-1$,
and hence $\kappa\ge\sum_{j=1}^{d-1}\chi_{j}>0$. When $d=1$, we
have $\kappa=\chi_{1}\dim\mu$, and the no-exact-overlaps assumption
implies that $\mu$ is not a point mass. Since every nontrivial self-similar
measure has positive dimension, it follows that $\kappa>0$ also in
this case.
\end{rem*}
\begin{rem}
\label{rem:gamma>1}Under the assumptions of the proposition, we have
$\gamma>1$. Indeed, by the definition of the Lyapunov dimension (see
\cite[Lemma 6.6]{Rap_SA_diag}),
\[
\dim\mu<\min\{\dim_{L}(\Phi,p),d\}\le d-1+\frac{H(p)-\sum_{j=1}^{d-1}\chi_{j}}{\chi_{d}},
\]
which implies that $\kappa<H(p)$, and hence $\gamma>1$.
\end{rem}

\begin{proof}
Let $M,k,n\in\mathbb{Z}_{>0}$ and $0<\eta<1$ be with
\[
1\ll M,k,\eta^{-1}\:\text{ and }\:M,\eta^{-1}\ll n.
\]
Write $\gamma':=\frac{1}{4}+\frac{3H(p)}{4\kappa}$ and $a_{n}':=\left\lceil \gamma'n\right\rceil -1$.
Setting $F:=\mathrm{supp}\left(\theta_{n}\right)$, it follows from
Theorem \ref{thm:lb on ber cont} that
\begin{equation}
k\left(H(\theta_{n})-H\left(\theta_{n},\mathcal{E}_{a_{n}'}\right)\right)-\log\left|kF\right|\le Mk^{3}\sum_{\ell=a_{n}'-M}^{\infty}c_{\ell}\left(\theta_{n}\right).\label{eq:by pair prop}
\end{equation}

Since $\kappa<H(p)$ and $M\ll n$, we may assume that $a_{n}\le a_{n}'-M$.
Additionally, since $\Phi$ has no exact overlaps,
\begin{equation}
H(\theta_{n})=H\left(\left(p_{u}\right)_{u\in\Lambda^{n}}\right)=nH(p).\label{eq:ent of theta_n}
\end{equation}

Since $\kappa>0$ and $\eta^{-1}\ll n$, it follows from Lemma \ref{lem:entr-dimens}
that
\[
H\left(\mu,\mathcal{E}_{a_{n}'}\right)\le a_{n}'\left(1+\eta\right)\kappa\le n\left(1+\eta\right)\left(\frac{\kappa}{4}+\frac{3H(p)}{4}\right).
\]
By the concavity of entropy, from (\ref{eq:commens part by T_x})
and since $1\ll M$,
\[
H\left(\mu,\mathcal{E}_{a_{n}'}\right)=H\left(\theta_{n}*S_{\lambda^{n}}\mu,\mathcal{E}_{a_{n}'}\right)\ge H\left(\theta_{n},\mathcal{E}_{a_{n}'}\right)-M.
\]
Since $M,\eta^{-1}\ll n$, we may assume that $M\le n\eta\left(\frac{\kappa}{4}+\frac{3H(p)}{4}\right)$.
Combining all of this, we obtain
\begin{equation}
H\left(\theta_{n},\mathcal{E}_{a_{n}'}\right)\le n\left(1+2\eta\right)\left(\frac{\kappa}{4}+\frac{3H(p)}{4}\right).\label{eq:ub on dyad ent of theta_n}
\end{equation}

Recall that $\varphi_{i}(x)=\lambda x+\tau_{i}$ for each $i\in\Lambda$
and $x\in\mathbb{R}^{d}$. Setting $A:=\left\{ \tau_{i}\right\} _{i\in\Lambda}$,
\[
F=A+S_{\lambda}(A)+...+S_{\lambda^{n-1}}(A).
\]
Thus,
\begin{equation}
kF=kA+kS_{\lambda}(A)+...+kS_{\lambda^{n-1}}(A).\label{eq:kF=00003D}
\end{equation}
For $q\in\mathbb{Z}_{\ge0}$ and $x\in kS_{\lambda^{q}}(A)$, there
exist integers $\left\{ l_{i}\right\} _{i\in\Lambda}\subset\left\{ 0,...,k\right\} $
such that $x=\sum_{i\in\Lambda}l_{i}\lambda^{q}\tau_{i}$, which implies
that $\left|kS_{\lambda^{q}}(A)\right|\le(k+1)^{|\Lambda|}$. Moreover,
given finite subsets $B_{1},...,B_{m}\subset\mathbb{R}^{d}$,
\[
\left|B_{1}+...+B_{m}\right|\le\prod_{i=1}^{m}\left|B_{i}\right|.
\]
Consequently, by (\ref{eq:kF=00003D}),
\[
\log\left|kF\right|\le n\left|\Lambda\right|\log(k+1).
\]

From the last inequality, since $a_{n}\le a_{n}'-M$, and by (\ref{eq:by pair prop}),
(\ref{eq:ent of theta_n}) and (\ref{eq:ub on dyad ent of theta_n}),
\begin{equation}
kn\left(H(p)-\left(1+2\eta\right)\left(\frac{\kappa}{4}+\frac{3H(p)}{4}\right)-\left|\Lambda\right|\frac{\log(k+1)}{k}\right)\le Mk^{3}\sum_{\ell=a_{n}}^{\infty}c_{\ell}\left(\theta_{n}\right).\label{eq:bands prop fin eq}
\end{equation}
Setting
\[
\delta:=\frac{1}{2}k^{-2}M^{-1}\left(H(p)-\left(1+2\eta\right)\left(\frac{\kappa}{4}+\frac{3H(p)}{4}\right)-\left|\Lambda\right|\frac{\log(k+1)}{k}\right),
\]
it follows from $\kappa<H(p)$ and $1\ll\eta^{-1},k$ that we may
assume that $\delta>0$. Moreover, by (\ref{eq:bands prop fin eq}),
there exists an integer $b_{n}\ge a_{n}$ such that $\sum_{\ell=a_{n}}^{b_{n}}c_{\ell}\left(\theta_{n}\right)\ge\delta n$,
which completes the proof of the proposition.
\end{proof}

\subsection{Proof of the main theorem for measures}

We can now prove Theorem \ref{thm:main thm for measures}, which is
the following statement.
\begin{thm*}
Suppose that $\Phi_{j}$ has no exact overlaps for each $1\le j\le d$.
Then $\dim\mu=\min\left\{ \dim_{L}(\Phi,p),d\right\} $.
\end{thm*}
\begin{proof}
The proof is carried out by induction on $d$. Thus, assume that the
theorem holds whenever the dimension of the ambient space is strictly
less than $d$. Since $\min\left\{ \dim_{L}(\Phi,p),d\right\} $ is
always an upper bound for $\dim\mu$, we only need to show that $\dim\mu\ge\min\left\{ \dim_{L}(\Phi,p),d\right\} $.

As shown in \cite[Section 5.5]{RapRenBerRd} (see also \cite[Section 6.4]{Rap_SA_diag}),
by the induction hypothesis and the Ledrappier--Young formula (see
\cite[Theorem 1.4]{MR4557759}), it follows that $\dim\mu=\dim_{L}(\Phi,p)$
whenever $\dim\pi_{J}\mu<|J|$ for some proper subset $J$ of $[d]$.
Thus, we may assume that $\dim\pi_{J}\mu=|J|$ for each $J\subsetneq[d]$.

Assume by contradiction that $\dim\mu<\min\left\{ \dim_{L}(\Phi,p),d\right\} $.
Let $0<\delta<1$ and $m,q\in\mathbb{Z}_{>0}$ be with $1\ll\delta^{-1},m$
and $\delta^{-1},m\ll q$, and let $T,n_{1},...,n_{q}\in\mathbb{Z}_{>0}$
be with
\begin{equation}
m\ll n_{1}\ll...\ll n_{q}\ll T.\label{eq:rel between params in main pf}
\end{equation}

Recall that
\[
\kappa:=\chi_{d}\dim\mu-\sum_{j=1}^{d-1}(\chi_{d}-\chi_{j})\:\text{ and }\:\gamma:=\frac{1}{2}\left(1+\frac{H(p)}{\kappa}\right),
\]
and that for each $n\in\mathbb{Z}_{>0}$ we set $a_{n}:=\left\lceil \gamma n\right\rceil $.
Since the IFSs $\Phi_{j}$ have no exact overlaps, it is clear that
the same holds for $\Phi$. Hence, by Proposition \ref{prop:pair mass in finite scale bands},
for each $1\le i\le q$ there exists an integer $b_{n_{i}}\ge a_{n_{i}}$
such that
\begin{equation}
\sum_{\ell=a_{n_{i}}}^{b_{n_{i}}}c_{\ell}\left(\theta_{n_{i}}\right)\ge\delta n_{i}.\label{eq:sum of c's>=00003Ddelta n_i}
\end{equation}
As pointed out in Remark \ref{rem:gamma>1}, from $\dim\mu<\min\left\{ \dim_{L}(\Phi,p),d\right\} $
it follows that $\kappa<H(p)$, which implies that $\gamma>1$. Thus,
by (\ref{eq:rel between params in main pf}), we may assume that $a_{n_{1}}>m$,
$T/2\ge b_{n_{q}}$, and
\begin{equation}
a_{n_{i}}-n_{i}>b_{n_{i'}}\text{ for all }1\le i'<i\le q.\label{eq:a_=00007Bn_i=00007D>B_=00007Bn_=00007Bi-1=00007D=00007D}
\end{equation}

For each $1\le i\le q$ set $K_{i}:=\left\lfloor \frac{T}{2n_{i}}\right\rfloor $.
Let $1\le l\le T$ be an integer, and write
\[
\mathcal{I}:=\left\{ [kn_{i},(k+1)n_{i})\::\:1\le i\le q,\:0\le k\le K_{i}\text{ and }a_{n_{i}}\le l+m-kn_{i}\le b_{n_{i}}\right\} .
\]
Let $1\le i'<i\le q$ and $k,k'\in\mathbb{Z}_{\ge0}$ be such that
$a_{n_{i}}\le l+m-kn_{i}$ and $l+m-k'n_{i'}\le b_{n_{i'}}$. By (\ref{eq:a_=00007Bn_i=00007D>B_=00007Bn_=00007Bi-1=00007D=00007D}),
\[
l+m-kn_{i}\ge a_{n_{i}}>b_{n_{i'}}+n_{i}\ge l+m-k'n_{i'}+n_{i}.
\]
Hence $k'n_{i'}\ge kn_{i}+n_{i}$, which implies that the intervals
in $\mathcal{I}$ are disjoint.

Consequently, assuming $\mathcal{I}\ne\emptyset$, it is possible
to list the intervals in $\mathcal{I}$ as $[\alpha_{1},\beta_{1}),...,[\alpha_{N},\beta_{N})$
with $\beta_{j}\le\alpha_{j+1}$ for each $1\le j<N$. Thus, by (\ref{eq:lb and ub on g})
and (\ref{eq:monotonicity of g}),
\begin{multline*}
d\log\left\lceil 2\lambda_{d}^{-m}\right\rceil \ge g_{l,m}(\alpha_{1})-g_{l,m}(\beta_{N})\ge\sum_{j=1}^{N}\left(g_{l,m}(\alpha_{j})-g_{l,m}(\beta_{j})\right)\\
=\sum_{i=1}^{q}\sum_{k=0}^{K_{i}}1_{\left\{ a_{n_{i}}\le l+m-kn_{i}\le b_{n_{i}}\right\} }\left(g_{l,m}\left(kn_{i}\right)-g_{l,m}\left((k+1)n_{i}\right)\right).
\end{multline*}
From this and by Proposition \ref{prop:ent increase}, we obtain that
for every integer $1\le l\le T$
\begin{equation}
d\log\left\lceil 2\lambda_{d}^{-m}\right\rceil \ge\delta\sum_{i=1}^{q}\sum_{k=0}^{K_{i}}1_{\left\{ a_{n_{i}}\le l+m-kn_{i}\le b_{n_{i}}\right\} }c_{l+m-kn_{i}}\left(\theta_{n_{i}}\right).\label{eq:2logM>=00003D}
\end{equation}

For $1\le i\le q$ and $0\le k\le K_{i}$,
\[
1+m-kn_{i}\le a_{n_{i}}\:\text{ and }\:b_{n_{i}}\le T+m-kn_{i}.
\]
Hence, by (\ref{eq:sum of c's>=00003Ddelta n_i}),
\[
\sum_{l=1}^{T}1_{\left\{ a_{n_{i}}\le l+m-kn_{i}\le b_{n_{i}}\right\} }c_{l+m-kn_{i}}\left(\theta_{n_{i}}\right)=\sum_{l=1+m-kn_{i}}^{T+m-kn_{i}}1_{\left\{ a_{n_{i}}\le l\le b_{n_{i}}\right\} }c_{l}\left(\theta_{n_{i}}\right)\ge\delta n_{i}.
\]
Summing (\ref{eq:2logM>=00003D}) over $1\le l\le T$ and using the
preceding estimate, we obtain
\[
Td\log\left\lceil 2\lambda_{d}^{-m}\right\rceil \ge\delta^{2}\sum_{i=1}^{q}\sum_{k=0}^{K_{i}}n_{i}\ge\delta^{2}qT/2.
\]
Since $\delta^{-1},m\ll q$, this yields the desired contradiction
and completes the proof.
\end{proof}

\section{\label{sec:Proof-of-Theorem lb on ber cont}Proof of Theorem \ref{thm:lb on ber cont}}

In this section, we prove Theorem \ref{thm:lb on ber cont}. Our proof
extends the argument used in \cite[Lemma 3.2]{OpenAI-EO} and requires
several modifications to accommodate the higher-dimensional non-conformal
setting. We also simplify the argument by replacing the random partitions
employed in \cite{OpenAI-EO} with deterministic adapted partitions,
leading to a more direct and transparent proof.

Throughout this section, fix $k,n\in\mathbb{Z}_{>0}$ and a finitely
supported measure $\nu\in\mathcal{M}(\mathbb{R}^{d})$. Set $F:=\mathrm{supp}(\nu)$,
and for each $1\le j\le d$, write $m_{j}:=\left\lceil 1/\lambda_{j}\right\rceil +1$.

\subsection{Construction of adapted partitions}

For each rectangle $Q\subset\mathbb{R}^{d}$ with $\nu(Q)>0$, write
$\alpha_{Q}$ for the mean of $\nu_{Q}$; that is, $\alpha_{Q}:=\int x\:d\nu_{Q}(x)$.
We begin by constructing nested rectangular partitions $\left\{ \mathcal{Q}_{l}\right\} _{l\ge n}$
of $\mathbb{R}^{d}$ whose cells have side lengths comparable to those
of the non-conformal partitions $\mathcal{E}_{l}$. These partitions
are adapted to $\nu$ in the sense that, for each $l\ge n$ and $Q\in\mathcal{Q}_{l}$
with $\nu(Q)>0$, the vector $\alpha_{Q}$ remains separated, at the
appropriate non-conformal scales, from the portions of the boundaries
of atoms of $\mathcal{Q}_{l+1}$ that lie in the interior of $Q$.
\begin{lem}
\label{lem:sequence of partitions}There exists a sequence of partitions
$\left\{ \mathcal{Q}_{l}\right\} _{l\ge n}$ of $\mathbb{R}^{d}$
into rectangles of the form $\times_{j=1}^{d}[a_{j},b_{j})$ such
that $\mathcal{Q}_{n}=\mathcal{E}_{n}$ and for each $l\ge n$ and
$\times_{j=1}^{d}[a_{j},b_{j})=Q\in\mathcal{Q}_{l}$ the following
properties are satisfied:
\begin{enumerate}
\item \label{enu:refinment prop of Q_j}$\mathcal{Q}_{l+1}$ refines $\mathcal{Q}_{l}$;
\item \label{enu:diam prop of Q_j}$1/2\le\left(b_{j}-a_{j}\right)\lambda_{j}^{-l}\le m_{j}$
for every $1\le j\le d$;
\item for each $1\le j\le d$ there exists a finite partition $\mathcal{I}_{Q,j}$
of $[a_{j},b_{j})$ into half-open intervals such that
\[
\left\{ Q'\in\mathcal{Q}_{l+1}\::\:Q'\subset Q\right\} =\left\{ \times_{j=1}^{d}I_{j}\::\:I_{j}\in\mathcal{I}_{Q,j}\text{ for }1\le j\le d\right\} ;
\]
\item \label{enu:1 or m_j prop of Q_j}$\left|\mathcal{I}_{Q,j}\right|$
is equal to $1$ or $m_{j}$ for each $1\le j\le d$;
\item \label{enu:dist to bd prop of Q_j}assuming $\nu(Q)>0$, for every
$1\le j\le d$ and $I\in\mathcal{I}_{Q,j}$ with $\overline{I}\subset(a_{j},b_{j})$
we have $\mathrm{dist}\left(\partial I,\pi_{j}\left(\alpha_{Q}\right)\right)\ge\lambda_{j}^{l}/\left(2m_{j}\right)$.
\end{enumerate}
\end{lem}

\begin{proof}
We construct the sequence $\left\{ \mathcal{Q}_{l}\right\} _{l\ge n}$
by induction on $l$. Set $\mathcal{Q}_{n}=\mathcal{E}_{n}$, let
$l\ge n$, and suppose that $\left\{ \mathcal{Q}_{i}\right\} _{i=n}^{l}$
has already been defined so that all of the required properties are
satisfied.

Fix $\times_{j=1}^{d}[a_{j},b_{j})=Q\in\mathcal{Q}_{l}$, and let
$1\le j\le d$ be given. In what follows, we define the set $\mathcal{I}_{Q,j}$
appearing in the statement of the lemma. If $b_{j}-a_{j}\le m_{j}\lambda_{j}^{l+1}$,
set $\mathcal{I}_{Q,j}:=\left\{ [a_{j},b_{j})\right\} $.

Suppose that $b_{j}-a_{j}>m_{j}\lambda_{j}^{l+1}$. In this case we
take $\mathcal{I}_{Q,j}$ to be $\left\{ [x_{i},x_{i+1})\right\} _{i=0}^{m_{j-1}}$,
where $a_{j}=x_{0}<...<x_{m_{j}}=b_{j}$ are defined as follows. Write
$\epsilon:=\lambda_{j}^{l}/(2m_{j})$, for each $0\le i\le m_{j}$
set $t_{i}:=a_{j}+i\frac{b_{j}-a_{j}}{m_{j}}$, and note that
\begin{equation}
\left(b_{j}-a_{j}\right)/m_{j}>\lambda_{j}^{l+1}\ge\lambda_{j}^{l}/m_{j}=2\epsilon.\label{eq:>2epsilon}
\end{equation}
If $\nu(Q)=0$, set $x_{i}:=t_{i}$ for each $0\le i\le m_{j}$. Suppose
that $\nu(Q)>0$, and set $\gamma:=\pi_{j}\left(\alpha_{Q}\right)$.
If $\left|t_{i}-\gamma\right|\ge\epsilon$ for all $1\le i<m_{j}$,
we again set $x_{i}:=t_{i}$ for each $0\le i\le m_{j}$.

Suppose next that there exists $1\le i_{0}<m_{j}$ such that $\left|t_{i_{0}}-\gamma\right|<\epsilon$.
From this and (\ref{eq:>2epsilon}) we obtain that $\left|t_{i}-\gamma\right|>\epsilon$
for each $i\in\{0,...,m_{j}\}\setminus\{i_{0}\}$, and so $i_{0}$
is uniquely determined. We now define $x_{i}:=t_{i}$ for each $i\in\{0,...,m_{j}\}\setminus\{i_{0}\}$,
and
\[
x_{i_{0}}:=\begin{cases}
t_{i_{0}}+\epsilon & \text{ if }\gamma\in(t_{i_{0}}-\epsilon,t_{i_{0}}]\\
t_{i_{0}}-\epsilon & \text{ if }\gamma\in(t_{i_{0}},t_{i_{0}}+\epsilon)
\end{cases}.
\]
This completes the construction of $\mathcal{I}_{Q,j}$.

Assuming $b_{j}-a_{j}>m_{j}\lambda_{j}^{l+1}$, note that each interval
$I$ in $\mathcal{I}_{Q,j}$ has length between $\left(b_{j}-a_{j}\right)/m_{j}-\epsilon$
and $\left(b_{j}-a_{j}\right)/m_{j}+\epsilon$. Thus,
\begin{equation}
\mathrm{diam}(I)\ge\frac{b_{j}-a_{j}}{m_{j}}-\epsilon\ge\lambda_{j}^{l+1}-\lambda_{j}^{l}/(2m_{j})>\lambda_{j}^{l+1}/2.\label{eq:lb on diam I}
\end{equation}
Moreover, since the required properties hold for $\mathcal{Q}_{l}$,
we have $\left(b_{j}-a_{j}\right)\lambda_{j}^{-l}\le m_{j}$. Hence,
\begin{equation}
\mathrm{diam}(I)\le\frac{b_{j}-a_{j}}{m_{j}}+\epsilon\le\lambda_{j}^{l}+\lambda_{j}^{l}/(2m_{j})\le\lambda_{j}^{l+1}m_{j},\label{eq:ub on diam I}
\end{equation}
where the last inequality follows from $m_{j}\lambda_{j}\ge1+\lambda_{j}\ge1+1/\left(2m_{j}\right)$.

Setting
\[
\mathcal{Q}_{l+1}:=\bigcup_{Q\in\mathcal{Q}_{l}}\left\{ \times_{j=1}^{d}I_{j}\::\:I_{j}\in\mathcal{I}_{Q,j}\text{ for }1\le j\le d\right\} ,
\]
it follows easily from the construction and from (\ref{eq:lb on diam I})
and (\ref{eq:ub on diam I}) that $\left\{ \mathcal{Q}_{i}\right\} _{i=n}^{l+1}$
satisfies all of the required properties. This completes the induction
and the proof of the lemma.
\end{proof}
For the rest of this section, let $\left\{ \mathcal{Q}_{l}\right\} _{l\ge n}$
be the sequence of partitions constructed in Lemma \ref{lem:sequence of partitions}.
The following lemma, whose proof we omit, follows directly from the
properties listed in Lemma \ref{lem:sequence of partitions}.
\begin{lem}
\label{lem:lb on dist to alpha}Let $l\ge n$ and $Q\in\mathcal{Q}_{l}$
be with $\nu(Q)>0$, let $x\in Q$, and suppose that $\mathcal{Q}_{l+1}(\alpha_{Q})\ne\mathcal{Q}_{l+1}(x)$.
Then there exists $1\le j\le d$ such that $\left|\pi_{j}\left(x-\alpha_{Q}\right)\right|\ge\lambda_{j}^{l}/\left(2m_{j}\right)$.
\end{lem}

\subsection{Upper bound on entropy conditioned on the sum}

In what follows, we write $\mathbb{R}^{dk}$ in place of $\left(\mathbb{R}^{d}\right)^{k}$.
For $l\ge n$, write
\[
\mathcal{Q}_{l}^{k}:=\left\{ Q_{1}\times...\times Q_{k}\::\:Q_{1},...,Q_{k}\in\mathcal{Q}_{l}\right\} ,
\]
which forms a partition of $\mathbb{R}^{dk}$. Denote by $\nu^{\times k}$
and $\nu^{*k}$ the self-product and self-convolution of $\nu$ with
itself $k$ times. Let $\mathcal{F}$ be the partition of $\mathbb{R}^{dk}$
according to the sum of the coordinates; that is,
\[
\mathcal{F}:=\left\{ \left\{ (x_{1},...,x_{k})\in\mathbb{R}^{dk}\::\:\sum_{i=1}^{k}x_{i}=y\right\} \::\:y\in\mathbb{R}^{d}\right\} .
\]

Let $\psi:\mathbb{R}^{d}\rightarrow[0,\infty)$ be defined by
\[
\psi(x)=\sum_{q\in\mathbb{Z}}1_{\left\{ \left|\lambda^{1-q}x\right|_{\infty}<1\le\left|\lambda^{-q}x\right|_{\infty}\right\} }\lambda_{1}^{q-1}\text{ for }x\in\mathbb{R}^{d}.
\]
Note that
\begin{equation}
|x|_{\infty}\le\psi(x)\text{ for }x\in\mathbb{R}^{d}\text{ with }|x|_{\infty}\le1,\label{eq:|.|_inf<=00003Dpsi}
\end{equation}
and also
\begin{equation}
\psi(x)\le\psi(rx)\text{ for }x\in\mathbb{R}^{d}\text{ and }\left(r_{1},...,r_{d}\right)=r\in\mathbb{R}_{>0}^{d}\text{ with }\min_{1\le j\le d}|r_{j}|\ge1.\label{eq:psi(x)<=00003Dpsi(rx)}
\end{equation}

The following statement is the main result of this subsection.
\begin{lem}
\label{lem:H <=00003D double integral}Let $l\ge n$ and $Q_{1}\times...\times Q_{k}=Q\in\mathcal{Q}_{l}^{k}$
be with $\nu^{\times k}(Q)>0$. Then
\begin{equation}
H\left(\left(\nu^{\times k}\right)_{Q},\mathcal{Q}_{l+1}^{k}\mid\mathcal{F}\right)\le Mk^{2}\sum_{i=1}^{k}\int\int\psi\left(\lambda^{-l}(x-y)\right)\:d\nu_{Q_{i}}(y)\:d\nu_{Q_{i}}(x),\label{eq:thing to prove in db int lem}
\end{equation}
where $M$ is a global constant depending only on $d$ and $\lambda$.
\end{lem}

The proof of Lemma \ref{lem:H <=00003D double integral} relies on
the following simple lemma, which follows easily from the concavity
of the logarithm. We therefore omit its proof.
\begin{lem}
\label{lem:elemen bin ent lem}For every probability vector $q=(q_{1},q_{2})$
we have $H(q)\le3q_{1}^{1/2}$, where $H(q):=-q_{1}\log q_{1}-q_{2}\log q_{2}$.
\end{lem}

\begin{proof}[Proof of Lemma \ref{lem:H <=00003D double integral}]
Set $\xi:=\left(\nu^{\times k}\right)_{Q}$, and note that $\xi=\nu_{Q_{1}}\times...\times\nu_{Q_{k}}$.
For each $1\le i\le k$, write $\alpha_{i}:=\int x\:d\nu_{Q_{i}}(x)$
and
\[
A_{i}:=\left\{ (x_{1},...,x_{k})\in\mathbb{R}^{dk}\::\:\left|\pi_{j}(x_{i}-\alpha_{i})\right|\ge\frac{\lambda_{j}^{l}}{8km_{j}}\text{ for some }1\le j\le d\right\} .
\]
Set
\[
E:=\left\{ x\in\mathbb{R}^{dk}\::\:\#\left\{ 1\le i\le k\::\:x\in A_{i}\right\} \ge2\right\} ,
\]
\[
B:=\left\{ (x_{1},...,x_{k})\in\mathbb{R}^{dk}\::\:\left|\pi_{j}\left(\sum_{i=1}^{k}x_{i}-\sum_{i=1}^{k}\alpha_{i}\right)\right|\ge\frac{\lambda_{j}^{l}}{4m_{j}}\text{ for some }1\le j\le d\right\} ,
\]
\[
\mathcal{E}:=\left\{ E,\mathbb{R}^{dk}\setminus E\right\} \:\text{ and }\:\mathcal{B}=\left\{ B,\mathbb{R}^{dk}\setminus B\right\} .
\]
The partition $\mathcal{F}$ is clearly finer than the partition $\mathcal{B}$.
Thus,
\begin{multline}
H\left(\xi,\mathcal{Q}_{l+1}^{k}\mid\mathcal{F}\right)\le H\left(\xi,\mathcal{Q}_{l+1}^{k}\vee\mathcal{E}\mid\mathcal{B}\right)\le H\left(\xi,\mathcal{E}\right)+H\left(\xi,\mathcal{Q}_{l+1}^{k}\mid\mathcal{B}\vee\mathcal{E}\right)\\
=H\left(\xi,\mathcal{E}\right)+\xi(E)\cdot H\left(\xi_{E},\mathcal{Q}_{l+1}^{k}\mid\mathcal{B}\right)+\xi(E^{c})\cdot H\left(\xi_{E^{c}},\mathcal{Q}_{l+1}^{k}\mid\mathcal{B}\right).\label{eq:=0000234 in pair prop}
\end{multline}

Since
\[
E\subset\bigcup_{1\le i_{1}<i_{2}\le k}A_{i_{1}}\cap A_{i_{2}}
\]
and $A_{i_{1}},A_{i_{2}}$ are $\xi$-independent for every $1\le i_{1}<i_{2}\le k$,
we have
\[
\xi(E)\le\sum_{1\le i_{1}<i_{2}\le k}\xi\left(A_{i_{1}}\cap A_{i_{2}}\right)=\sum_{1\le i_{1}<i_{2}\le k}\xi(A_{i_{1}})\xi(A_{i_{2}})\le\left(\sum_{i=1}^{k}\xi(A_{i})\right)^{2}.
\]
Thus, by Lemma \ref{lem:elemen bin ent lem},
\begin{equation}
H\left(\xi,\mathcal{E}\right)\le3\sum_{i=1}^{k}\xi(A_{i}).\label{eq:=0000235 in pair prop}
\end{equation}

Since $\xi$ is supported on a single atom of $\mathcal{Q}_{l}^{k}$
and by property (\ref{enu:1 or m_j prop of Q_j}) in Lemma \ref{lem:sequence of partitions},
\begin{equation}
H\left(\xi_{Y},\mathcal{Q}_{l+1}^{k}\right)\le k\sum_{j=1}^{d}\log m_{j}\le dm_{d}k\;\text{ for all }Y\subset\mathbb{R}^{dk}\text{ with }\xi(Y)>0.\label{eq:=0000236 in pair prop}
\end{equation}
From this and since $E\subset\cup_{i=1}^{k}A_{i}$,
\begin{equation}
\xi(E)\cdot H\left(\xi_{E},\mathcal{Q}_{l+1}^{k}\mid\mathcal{B}\right)\le dm_{d}k\sum_{i=1}^{k}\xi(A_{i}).\label{eq:=0000237 in pair prop}
\end{equation}

We have
\begin{multline}
\xi(E^{c})\cdot H\left(\xi_{E^{c}},\mathcal{Q}_{l+1}^{k}\mid\mathcal{B}\right)\\
=\xi\left(E^{c}\cap B\right)\cdot H\left(\xi_{E^{c}\cap B},\mathcal{Q}_{l+1}^{k}\right)+\xi\left(E^{c}\cap B^{c}\right)\cdot H\left(\xi_{E^{c}\cap B^{c}},\mathcal{Q}_{l+1}^{k}\right).\label{eq:=0000238 in pair prop}
\end{multline}
For $(x_{1},...,x_{k})\in\mathbb{R}^{dk}\setminus\cup_{i=1}^{k}A_{i}$
and $1\le j\le d$
\[
\left|\pi_{j}\left(\sum_{i=1}^{k}x_{i}-\sum_{i=1}^{k}\alpha_{i}\right)\right|\le\sum_{i=1}^{k}\left|\pi_{j}\left(x_{i}-\alpha_{i}\right)\right|<\frac{\lambda_{j}^{l}}{8m_{j}},
\]
which implies that $B\subset\cup_{i=1}^{k}A_{i}$. From this and by
(\ref{eq:=0000236 in pair prop}),
\begin{equation}
\xi\left(E^{c}\cap B\right)\cdot H\left(\xi_{E^{c}\cap B},\mathcal{Q}_{l+1}^{k}\right)\le dm_{d}k\sum_{i=1}^{k}\xi(A_{i}).\label{eq:=0000239 in pair prop}
\end{equation}

Set $\alpha:=\left(\alpha_{1},...,\alpha_{k}\right)$, let $\left(x_{1},...,x_{k}\right)=x\in Q\cap E^{c}\cap B^{c}$,
and assume by contradiction that $\mathcal{Q}_{l+1}^{k}(x)\ne\mathcal{Q}_{l+1}^{k}(\alpha)$.
Let $1\le b\le k$ be such that $\mathcal{Q}_{l+1}(x_{b})\ne\mathcal{Q}_{l+1}(\alpha_{b})$.
By Lemma \ref{lem:lb on dist to alpha}, there exists $1\le j\le d$
such that $\left|\pi_{j}\left(x_{b}-\alpha_{b}\right)\right|\ge\lambda_{j}^{l}/\left(2m_{j}\right)$,
which implies $x\in A_{b}$. Since $x\notin E$ and by the definition
of the sets $A_{i}$, we obtain that $\left|\pi_{j}\left(\alpha_{i}-x_{i}\right)\right|<\lambda_{j}^{l}/\left(8km_{j}\right)$
for all $i\in\{1,...,k\}\setminus\{b\}$. From all of this together
with $x\notin B$, we get
\begin{multline*}
\lambda_{j}^{l}/\left(4m_{j}\right)>\left|\pi_{j}\left(\sum_{i=1}^{k}x_{i}-\sum_{i=1}^{k}\alpha_{i}\right)\right|\ge\left|\pi_{j}\left(\alpha_{b}-x_{b}\right)\right|-\sum_{i\in\{1,...,k\}\setminus\{b\}}\left|\pi_{j}\left(\alpha_{i}-x_{i}\right)\right|\\
\ge\lambda_{j}^{l}/\left(2m_{j}\right)-\lambda_{j}^{l}/\left(8m_{j}\right)>\lambda_{j}^{l}/\left(4m_{j}\right),
\end{multline*}
which yields the desired contradiction. Hence $\mathcal{Q}_{l+1}^{k}(x)=\mathcal{Q}_{l+1}^{k}(\alpha)$
for all $x\in Q\cap E^{c}\cap B^{c}$, which implies that
\[
H\left(\xi_{E^{c}\cap B^{c}},\mathcal{Q}_{l+1}^{k}\right)=0.
\]

From the last equality and by (\ref{eq:=0000238 in pair prop}) and
(\ref{eq:=0000239 in pair prop}),
\[
\xi(E^{c})\cdot H\left(\xi_{E^{c}},\mathcal{Q}_{l+1}^{k}\mid\mathcal{B}\right)\le dm_{d}k\sum_{i=1}^{k}\xi(A_{i}).
\]
From this, (\ref{eq:=0000234 in pair prop}), (\ref{eq:=0000235 in pair prop})
and (\ref{eq:=0000237 in pair prop}),
\begin{equation}
H\left(\xi,\mathcal{Q}_{l+1}^{k}\mid\mathcal{F}\right)\le3dm_{d}k\sum_{i=1}^{k}\xi(A_{i}).\label{eq:=00002310 in pair prop}
\end{equation}

Set $m:=\left(m_{1},...,m_{d}\right)$ and let $1\le i\le k$ be given.
Since $m_{d}\ge m_{j}$ for each $1\le j\le d$,
\[
\xi(A_{i})\le\nu_{Q_{i}}\left\{ x\in\mathbb{R}^{d}\::\:\max_{1\le j\le d}\lambda_{j}^{-l}m_{j}^{-1}\left|\pi_{j}(x-\alpha_{i})\right|\ge\frac{1}{8km_{d}^{2}}\right\} .
\]
Hence, by Markov's inequality and since $\alpha_{i}=\int y\:d\nu_{Q_{i}}(y)$,
\begin{eqnarray}
\xi(A_{i}) & \le & 8km_{d}^{2}\int\max_{1\le j\le d}\lambda_{j}^{-l}m_{j}^{-1}\left|\pi_{j}(x-\alpha_{i})\right|\:d\nu_{Q_{i}}(x)\nonumber \\
 & = & 8km_{d}^{2}\int\max_{1\le j\le d}\left|\int\pi_{j}\left(\lambda^{-l}m^{-1}(x-y)\right)\:d\nu_{Q_{i}}(y)\right|\:d\nu_{Q_{i}}(x)\nonumber \\
 & \le & 8km_{d}^{2}\int\int\left|\lambda^{-l}m^{-1}(x-y)\right|_{\infty}\:d\nu_{Q_{i}}(y)\:d\nu_{Q_{i}}(x).\label{eq:ud 1 on xi(A_i)}
\end{eqnarray}

By property (\ref{enu:diam prop of Q_j}) in Lemma \ref{lem:sequence of partitions},
\[
\left|\lambda^{-l}m^{-1}(x-y)\right|_{\infty}<1\text{ for all }x,y\in Q_{i}.
\]
Thus, by (\ref{eq:ud 1 on xi(A_i)}), (\ref{eq:|.|_inf<=00003Dpsi})
and (\ref{eq:psi(x)<=00003Dpsi(rx)}),
\begin{eqnarray*}
\xi(A_{i}) & \le & 8km_{d}^{2}\int\int\psi\left(\lambda^{-l}m^{-1}(x-y)\right)\:d\nu_{Q_{i}}(y)\:d\nu_{Q_{i}}(x)\\
 & \le & 8km_{d}^{2}\int\int\psi\left(\lambda^{-l}(x-y)\right)\:d\nu_{Q_{i}}(y)\:d\nu_{Q_{i}}(x).
\end{eqnarray*}
This together with (\ref{eq:=00002310 in pair prop}) implies (\ref{eq:thing to prove in db int lem}),
which completes the proof of the lemma.
\end{proof}

\subsection{Completion of the proof}

We can now complete the proof of Theorem \ref{thm:lb on ber cont},
which is the following statement.
\begin{thm*}
There exists an integer $M>1$, depending only on $d$ and $\lambda$,
such that
\[
k\left(H(\nu)-H\left(\nu,\mathcal{E}_{n}\right)\right)-\log\left|kF\right|\le Mk^{3}\sum_{\ell=n-M}^{\infty}c_{\ell}(\nu).
\]
\end{thm*}
\begin{proof}
Let $M$ be a large global constant depending only on $d$ and $\lambda$,
and let $L\in\mathbb{Z}_{\ge n}$ be such that $\left|Q\cap F\right|\le1$
for each $Q\in\mathcal{Q}_{L}$. We have
\begin{multline}
k\left(H(\nu)-H\left(\nu,\mathcal{E}_{n}\right)\right)=k\left(H\left(\nu,\mathcal{Q}_{L}\right)-H\left(\nu,\mathcal{Q}_{n}\right)\right)\\
=H\left(\nu^{\times k},\mathcal{Q}_{L}^{k}\right)-H\left(\nu^{\times k},\mathcal{Q}_{n}^{k}\right)=H\left(\nu^{\times k},\mathcal{Q}_{L}^{k}\mid\mathcal{Q}_{n}^{k}\right).\label{eq:=0000231 in pair prop}
\end{multline}
On $F^{k}$, the partition $\mathcal{Q}_{L}^{k}$ refines $\mathcal{F}$.
Thus, by (\ref{eq:=0000231 in pair prop}),
\begin{eqnarray}
k\left(H(\nu)-H\left(\nu,\mathcal{E}_{n}\right)\right) & = & H\left(\nu^{\times k},\mathcal{Q}_{L}^{k}\vee\mathcal{F}\mid\mathcal{Q}_{n}^{k}\right)\nonumber \\
 & \le & H\left(\nu^{\times k},\mathcal{F}\right)+H\left(\nu^{\times k},\mathcal{Q}_{L}^{k}\mid\mathcal{Q}_{n}^{k}\vee\mathcal{F}\right).\label{eq:=0000232 in pair prop}
\end{eqnarray}

Since $H\left(\nu^{\times k},\mathcal{F}\right)=H\left(\nu^{*k}\right)$
and $\mathrm{supp}\left(\nu^{*k}\right)=kF$, we have
\[
H\left(\nu^{\times k},\mathcal{F}\right)\le\log\left|kF\right|.
\]
Moreover,
\begin{multline*}
H\left(\nu^{\times k},\mathcal{Q}_{L}^{k}\mid\mathcal{Q}_{n}^{k}\vee\mathcal{F}\right)=\int H\left(\left(\nu^{\times k}\right)_{\mathcal{F}(x)},\mathcal{Q}_{L}^{k}\mid\mathcal{Q}_{n}^{k}\right)\:d\nu^{\times k}(x)\\
=\int\sum_{l=n}^{L-1}H\left(\left(\nu^{\times k}\right)_{\mathcal{F}(x)},\mathcal{Q}_{l+1}^{k}\mid\mathcal{Q}_{l}^{k}\right)\:d\nu^{\times k}(x)=\sum_{l=n}^{L-1}H\left(\nu^{\times k},\mathcal{Q}_{l+1}^{k}\mid\mathcal{Q}_{l}^{k}\vee\mathcal{F}\right).
\end{multline*}
Consequently, by (\ref{eq:=0000232 in pair prop}),
\begin{equation}
k\left(H(\nu)-H\left(\nu,\mathcal{E}_{n}\right)\right)\le\log\left|kF\right|+\sum_{l=n}^{L-1}H\left(\nu^{\times k},\mathcal{Q}_{l+1}^{k}\mid\mathcal{Q}_{l}^{k}\vee\mathcal{F}\right).\label{eq:=0000233 in pair prop}
\end{equation}

Fix $n\le l<L$. By Lemma \ref{lem:H <=00003D double integral}, for
all $Q_{1}\times...\times Q_{k}=Q\in\mathcal{Q}_{l}^{k}$ with $\nu^{\times k}(Q)>0$
\begin{equation}
H\left(\left(\nu^{\times k}\right)_{Q},\mathcal{Q}_{l+1}^{k}\mid\mathcal{F}\right)\le Mk^{2}\sum_{i=1}^{k}\int\int\psi\left(\lambda^{-l}(x-y)\right)\:d\nu_{Q_{i}}(y)\:d\nu_{Q_{i}}(x).\label{eq:=00002311 in pair prop}
\end{equation}
Setting
\[
\Gamma:=\sum_{Q\in\mathcal{Q}_{l}}\nu(Q)\cdot\nu_{Q}\times\nu_{Q}\in\mathcal{M}\left(\mathbb{R}^{d}\times\mathbb{R}^{d}\right),
\]
for each $1\le i\le k$ we have
\begin{multline*}
\sum_{\left(Q_{1}\times...\times Q_{k}\right)=Q\in\mathcal{Q}_{l}^{k}}\nu^{\times k}(Q)\int\int\psi\left(\lambda^{-l}(x-y)\right)\:d\nu_{Q_{i}}(y)\:d\nu_{Q_{i}}(x)\\
=\int\psi\left(\lambda^{-l}(x-y)\right)\:d\Gamma(x,y).
\end{multline*}
Thus, by (\ref{eq:=00002311 in pair prop}),
\begin{eqnarray}
H\left(\nu^{\times k},\mathcal{Q}_{l+1}^{k}\mid\mathcal{Q}_{l}^{k}\vee\mathcal{F}\right) & = & \sum_{Q\in\mathcal{Q}_{l}^{k}}\nu^{\times k}(Q)\cdot H\left(\left(\nu^{\times k}\right)_{Q},\mathcal{Q}_{l+1}^{k}\mid\mathcal{F}\right)\nonumber \\
 & \le & Mk^{3}\int\psi\left(\lambda^{-l}(x-y)\right)\:d\Gamma(x,y).\label{eq:=00002312 in pair prop}
\end{eqnarray}

By the definition of $\Gamma$ and by property (\ref{enu:diam prop of Q_j})
in Lemma \ref{lem:sequence of partitions}, for each $(x,y)\in\mathrm{supp}(\Gamma)$
and $1\le j\le d$ we have $\left|\pi_{j}\left(\lambda^{-l}(x-y)\right)\right|\le m_{j}$.
Thus, assuming $M$ is sufficiently large,
\[
\psi\left(\lambda^{-l}(x-y)\right)\le\lambda_{1}^{-M-1}\text{ for all }(x,y)\in\mathrm{supp}(\Gamma).
\]
Hence, since $\mathrm{supp}(\Gamma)\subset F^{2}$,
\begin{multline}
\int\psi\left(\lambda^{-l}(x-y)\right)\:d\Gamma(x,y)\\
=\sum_{q=-M}^{\infty}\lambda_{1}^{q-1}\cdot\Gamma\left\{ (x,y)\in F^{2}\::\:\left|\lambda^{1-q}\lambda^{-l}(x-y)\right|_{\infty}<1\le\left|\lambda^{-q}\lambda^{-l}(x-y)\right|_{\infty}\right\} \\
=\sum_{q=l-M}^{\infty}\lambda_{1}^{q-l-1}\cdot\Gamma\left\{ (x,y)\in F^{2}\::\:\left|\lambda^{1-q}(x-y)\right|_{\infty}<1\le\left|\lambda^{-q}(x-y)\right|_{\infty}\right\} .\label{eq:=00002313 in pair prop}
\end{multline}

Let $q\in\mathbb{Z}$, and recall from Definition \ref{def:c_ell(nu)}
that $\Theta_{q}(F)$ denotes the set of unordered pairs $\{x,y\}\subset F$
satisfying
\[
\left|\lambda^{1-q}(x-y)\right|_{\infty}<1\le\left|\lambda^{-q}(x-y)\right|_{\infty}.
\]
For $\{x,y\}=e\in\Theta_{q}(F)$, set $w_{e}:=\Gamma\left\{ (x,y)\right\} +\Gamma\left\{ (y,x)\right\} $.
Given $(x,y)\in F^{2}$, we have
\[
\Gamma\left\{ (x,y)\right\} =\Gamma\left\{ (y,x)\right\} =\nu\left(\mathcal{Q}_{l}(x)\right)\nu_{\mathcal{Q}_{l}(x)}\{x\}\nu_{\mathcal{Q}_{l}(x)}\{y\}.
\]
Thus, for each $x\in F$
\begin{multline*}
\frac{1}{2}\sum_{e\in\Theta_{q}(F)}1_{\{x\in e\}}w_{e}=\frac{1}{2}\sum_{y\in F}1_{\left\{ \left|\lambda^{1-q}(x-y)\right|_{\infty}<1\le\left|\lambda^{-q}(x-y)\right|_{\infty}\right\} }\left(\Gamma\left\{ (x,y)\right\} +\Gamma\left\{ (y,x)\right\} \right)\\
\le\sum_{y\in F}\nu\left(\mathcal{Q}_{l}(x)\right)\nu_{\mathcal{Q}_{l}(x)}\{x\}\nu_{\mathcal{Q}_{l}(x)}\{y\}\le\nu\{x\},
\end{multline*}
where the last inequality holds since $\nu_{\mathcal{Q}_{l}(x)}$
is a probability measure. From this and by the definition of $c_{q}(\nu)$
(see Definition \ref{def:c_ell(nu)}),
\[
c_{q}(\nu)\ge\sum_{e\in\Theta_{q}(F)}w_{e}=\Gamma\left\{ (x,y)\in F^{2}\::\:\left|\lambda^{1-q}(x-y)\right|_{\infty}<1\le\left|\lambda^{-q}(x-y)\right|_{\infty}\right\} .
\]

From the last inequality and by (\ref{eq:=00002313 in pair prop}),
\[
\int\psi\left(\lambda^{-l}(x-y)\right)\:d\Gamma(x,y)\le\sum_{q=l-M}^{\infty}\lambda_{1}^{q-l-1}\cdot c_{q}(\nu).
\]
Hence, by (\ref{eq:=00002312 in pair prop}),
\[
H\left(\nu^{\times k},\mathcal{Q}_{l+1}^{k}\mid\mathcal{Q}_{l}^{k}\vee\mathcal{F}\right)\le Mk^{3}\sum_{q=l-M}^{\infty}\lambda_{1}^{q-l-1}\cdot c_{q}(\nu),
\]
which holds for all $n\le l<L$. From this and by (\ref{eq:=0000233 in pair prop}),
\begin{multline*}
k\left(H(\nu)-H\left(\nu,\mathcal{E}_{n}\right)\right)-\log\left|kF\right|\le\sum_{l=n}^{L-1}Mk^{3}\sum_{q=l-M}^{\infty}\lambda_{1}^{q-l-1}\cdot c_{q}(\nu)\\
=Mk^{3}\sum_{q\in\mathbb{Z}}c_{q}(\nu)\sum_{l=1}^{\infty}1_{\left\{ n\le l<L\right\} }1_{\left\{ q\ge l-M\right\} }\lambda_{1}^{q-l-1}\\
\le Mk^{3}\sum_{q=n-M}^{\infty}c_{q}(\nu)\sum_{l=-\infty}^{q+M}\lambda_{1}^{q-l-1}\le\frac{M\lambda_{1}^{-M-1}}{1-\lambda_{1}}k^{3}\sum_{q=n-M}^{\infty}c_{q}(\nu),
\end{multline*}
which completes the proof of the theorem.
\end{proof}
\bibliographystyle{plain}
\bibliography{../../bibfile.bib}

$\newline$\textsc{Ariel Rapaport, Department of Mathematics, Technion, Haifa, Israel}$\newline$\textit{E-mail: }
\texttt{arapaport@technion.ac.il}
\end{document}